\documentclass[a4paper,12pt]{amsart}
\usepackage{amsmath,amssymb,amsthm,amsfonts}

\usepackage{mathtools}
\usepackage{enumitem}
\usepackage{graphicx}
\usepackage{tikz}
\usepackage{booktabs}
\usepackage{array}
\usepackage{hyperref}
\usepackage{cleveref}
\usepackage{geometry}
\usepackage{microtype}

\newtheorem{theorem}{Theorem}[section]
\newtheorem{lemma}[theorem]{Lemma}

\newtheorem{definition}[theorem]{Definition}

\title[]{Number of Subtrees in Trees with a Given Segment Sequence and multiple Branching Vertices}

\author{Eric Ould Dadah Andriantiana}

\address{Eric O. D. Andriantiana \\ Department of Mathematics (Pure and Applied) \\ Rhodes University \\ Makhanda, 6140, South Africa \\ and National Institute for Theoretical and Computational Sciences (NITheCS), Stellenbosch, South Africa\\ \textbf{ORCID} \url{0000-0003-2899-0483}}
\email{e.andriantiana@ru.ac.za}


\date{}

\begin{document}

\maketitle

% ============================================================
\begin{abstract}
This paper characterizes the tree with the maximum total number of subtrees among trees with a prescribed segment sequence $\ell=(\ell_1,\ldots,\ell_m)$ and at least $d$ branching vertices, where $d\in\{2,3\}$. The extremal tree has exactly $d$ branching vertices, all of degree $3$ except possibly one. Its non-pendent segments have minimum length, while its pendent segments are arranged so that the branching vertex of larger degree, if any, is incident with the longest segments, and the shortest segments are incident with a single branching vertex.

The proofs rely on subtree-increasing branch-switching and branch-transfer transformations.
\end{abstract}


% ============================================================
\section{Introduction}

Let $T$ be a tree, that is a connected graph without a cycle. A \emph{subtree} of $T$ is a connected subgraph of
$T$. Since $T$ is a tree, every connected subgraph is itself a tree . We denote by $N(T)$ the total
number of subtrees of $T$, and by $N_k(T)$ the number of subtrees of $T$
having exactly $k$ vertices. Thus
$$
N(T)=\sum_{k=1}^{|V(T)|}N_k(T).
$$

The enumeration of subtrees of trees is growing literature of more than two decades old. A series of papers by Székely et al. \cite{SzekelyWang2005}  and \cite{SzekelyWang2007} initiated it. Trees or binary trees with minimum or maximum number of subtrees are determined in  \cite{SzekelyWang2005}.  \cite{SzekelyWang2007} characterizes binary trees with $n$ leaves, which have the greatest number of subtrees.
Kirk and Wang determined the extremal trees with prescribed maximum degree \cite{KirkWang2008}. For a prescribed degree sequence, Zhang, Zhang, Gray and Wang characterized the trees maximizing the number of subtrees \cite{ZhangZhangGrayWang2013}. A similar result was obtained around the same time in \cite{AndriantianaWagnerWang2013}, among other results. These works also compare extremal trees corresponding to different degree sequences when one majorizes the other. Characterizations of extremal trees in several important classes, including $n$-vertex trees, $n$-vertex trees with bounded maximum degree, and $n$-vertex trees with a prescribed number of leaves, follow as corollaries.
More recently,
Andriantiana, Razanajatovo Misanantenaina and Wagner established a
general framework for several invariants, including the number of
subtrees, for trees with a fixed degree sequence
\cite{AndriantianaMisanantenainaWagner2021}.

A \emph{segment} of a tree is a path whose end-vertices have degree
different from $2$ and whose internal vertices all have degree $2$.
Thus its end-vertices are leaves or branching vertices. The lengths of
all segments, arranged in non-increasing order, form the
\emph{segment sequence} of the tree.

Andriantiana, Wagner
and Wang determined several extremal structures for trees with a fixed
segment sequence, including the extremal $n$-vertex tree for the number of
subtrees, as well as for matchings, independent sets, graph energy and
spectral moments \cite{AndriantianaWagnerWang2017}. In particular, the
starlike tree maximizes the number of subtrees of every fixed order and
hence also maximizes the total number of subtrees. Their work also
establishes that a tree minimizing the number of subtrees for a fixed
segment sequence must be a quasi-caterpillar. The segment-sequence
framework has subsequently been used for other indices, including the
Steiner Wiener index \cite{ZhangWangZhang2019} and cover-cost type
indices \cite{LiWang2020}. Subtree extremal problems under related
structural restrictions have also been studied for unicyclic graphs
with a fixed segment sequence \cite{AndriantianaWang2020}.

In this paper, we combine segment-sequence and degree constraints.
If
$$
(\ell_1,\ldots,\ell_m),
\qquad
\ell_1\geq\ell_2\geq\cdots\geq\ell_m\geq1,
$$
the starlike tree $S(\ell_1,\ldots,\ell_m)$ is obtained by identifying
one end of each of $m$ paths of lengths
$\ell_1,\ldots,\ell_m$. It has precisely one branching vertex when
$m\geq3$. Consequently, the unrestricted extremal tree is excluded as
soon as we require at least two branching vertices.

This leads to the following natural restricted extremal problem:
what is the tree with the largest number of subtrees among all trees
with a prescribed segment sequence and at least $d$ branching vertices?
We solve this problem for $d\in\{2,3\}$. 
For $d=2$, see Section \ref{Sec:2b}, our main result shows that an
extremal tree has exactly two branching vertices. The segment joining
them is a shortest segment, of length $\ell_m$, and the two remaining
shortest segments are attached to the branching vertex of degree $3$.
The other $m-3$ segments are attached to the branching vertex of degree
$m-2$. We denote this tree by $B=B(\ell_1,\ldots,\ell_m)$. 
It is obtained by joining two branching vertices $u$ and $v$ by a path of
length $\ell_m$, attaching the paths of lengths
$\ell_{m-2}$ and $\ell_{m-1}$ to $u$, and attaching the paths of lengths
$\ell_1,\ldots,\ell_{m-3}$ to $v$.

The total number of subtrees of this tree is
$$
N(B)=
P_1P_2+\ell_m(P_1+P_2)
+\sum_{i=1}^{m}\frac{\ell_i(\ell_i+1)}{2}-\ell_m,
$$
where
$$
P_1=\prod_{i=1}^{m-3}(\ell_i+1),
\qquad
P_2=(\ell_{m-2}+1)(\ell_{m-1}+1).
$$

The proof has two ingredients. First, a switching transformation reduces
the number of branching vertices without decreasing the number of
subtrees. Second, after reducing to two branching vertices, an explicit
formula for $N(T)$ reduces the remaining structural questions to
 inequalities involving products of the segment lengths.

Essentially similar approach, but more tedious, is used in Section \ref{sec:three_branching}
 to determine the structure of the tree with given segment sequence and at least three branching vertices.
 
\section{Preliminaries}
\label{Sec:Prel}
For a graph $G$, let $V(G)$ and $E(G)$ denote its vertex and edge sets,
and let $\deg(v)=\deg_G(v)$ denote the degree of $v$. The path with $n$ vertices is
denoted by $P_n$.

\begin{definition}
A \emph{segment} of a tree $T$ is a path whose end-vertices have degree
different from $2$ and whose internal vertices all have degree $2$.
Thus its end-vertices are either leaves or branching vertices.
\end{definition}

A vertex of a tree is called a \emph{branching vertex} if its degree is
at least $3$. The length of a path is its number of edges.

\begin{definition}
Let $T$ be a tree with $m$ segments, whose lengths, arranged in
non-increasing order, are
$$
\ell_1\geq\ell_2\geq\cdots\geq\ell_m.
$$
The sequence
$
(\ell_1,\ldots,\ell_m)
$
is called the \emph{segment sequence} of $T$.
\end{definition}

There are $\sum_{i=1}^{m}\ell_i$ edges and hence
$1+\sum_{i=1}^{m}\ell_i$ vertices in a tree with segment sequence
$\ell=(\ell_1,\ldots,\ell_m)$.

We write
$
\mathcal T(\ell_1,\ldots,\ell_m)
$
for the family of all trees having segment sequence
$(\ell_1,\ldots,\ell_m)$, and
$
\mathcal T^{\geq s}(\ell_1,\ldots,\ell_m)
$
for the subfamily consisting of trees having at least $s$ branching
vertices.

Recall the result that motivates the present paper.

The \emph{starlike tree}
$S(\ell_1,\ldots,\ell_m)$ is the tree obtained by identifying one end
of each of $m$ paths of lengths $\ell_1,\ldots,\ell_m$.

\begin{theorem}[\cite{AndriantianaWagnerWang2017}]
\label{Thm:Starlike}
Let
$
\ell_1\geq\ell_2\geq\cdots\geq\ell_m
$
be a segment sequence. For every positive integer $k$, among all trees
$T\in\mathcal T(\ell_1,\ldots,\ell_m)$,
$$
N_k(T)\leq N_k(S(\ell_1,\ldots,\ell_m)).
$$
If $2<k<|V(T)|$, equality holds only for the starlike tree.
\end{theorem}

Thus the unrestricted extremal tree has exactly one branching vertex.
It is therefore natural to ask for the extremal structure after trees
with only one branching vertex have been excluded.

%\subsection{Switching operations}

We shall use the following switching transformation. Let $u$ and $v$ be
vertices such that the internal vertices of the $u$--$v$ path have
degree $2$. If $v_1,\ldots,v_q$ are the neighbors of $v$ outside this
path, move each branch rooted at $v_i$ from $v$ to $u$; that is, replace
the edges $vv_i$ by $uv_i$. The resulting tree is denoted by $T'$.

The following lemma is popular in the study of subtrees. In \cite{LiWang2012} for example, its version for the total number of subtrees is not stated explicitly as a lemma, but it appears in the proof of Theorem 2. We provide a stronger version in terms of $N_k()$ and provide a proof.
\begin{lemma}
\label{Lem:Switch}
Let $T$ be a tree and let $u,v$ be vertices such that all internal
vertices of the $u$--$v$ path have degree $2$. Let $T'$ be obtained by
moving all branches incident with $v$, except the $u$--$v$ path, from
$v$ to $u$. Then
$$
N_k(T')\geq N_k(T)
$$
for every integer $k$ satisfying $1\leq k\leq |V(T)|$.
If neither $u$ nor $v$ is a leaf, then the inequality is strict whenever
$2<k<|V(T)|$.
\end{lemma}

\begin{proof}
Let $P$ be the $u$--$v$ path, and let $T_u$ and $T_v$ be the two
components obtained of $T-E(P)$ that contain $u$ and $v$, respectively.
Every subtree contained entirely in $T_u$, entirely in $T_v$, or entirely
in $P$ is preserved by the switching operation.

Now consider a subtree $S$ containing edges from both $T_u$ and $T_v$.
Because $S$ is connected, it contains the entire portion of $P$ joining
the parts of $S$ lying in $T_u$ and $T_v$. If $S$ contains a branch
rooted at some neighbor $v_i$ of $v$, then replacing the edge $vv_i$ by
$uv_i$ produces a connected subgraph with the same number of vertices in
$T'$. Applying this replacement simultaneously to all branches of $S$
incident with $v$ gives a subtree of $T'$ of the same order.

This correspondence is injective: the vertices of $S$ determine which
moved branches occur, and the inverse replacement is uniquely determined
for those branches. Hence
$$
N_k(T')\geq N_k(T).
$$

If neither $u$ nor $v$ is a leaf, then both sides of $P$ contain an edge
outside $P$. For $2<k<|V(T)|$, a subtree containing an edge from the branch moved from $v$ to $u$, together with $u$ and a nontrivial part containing some edge of 
 $P_u$, is present in $T'$ but not in $T$. Thus the inequality
is strict.
\end{proof}

The operation in Lemma \ref{Lem:Switch} is precisely the mechanism behind the fact that the
starlike tree maximizes the number of subtrees in the unrestricted
problem.

%We continue with a technical lemma

%\emph{branch-moving operation II}
\begin{lemma}\label{Lem:Seq}
Let $i_1\geq\cdots\geq i_r\geq1$, and let
$1\leq j\leq r-1$. Then the following hold.
\begin{itemize}
\item[(i)] If $j\geq r-j$, then
\[
\prod_{t=1}^{j+1}i_t+\prod_{t=j+2}^{r}i_t
\geq
\prod_{t=1}^{j}i_t+\prod_{t=j+1}^{r}i_t.
\]
The inequality is strict if $i_{j+1}\geq2$.

\item[(ii)] If $j\geq r-j$, then, for every permutation
$\sigma$ of $\{1,\ldots,r\}$,
\[
\prod_{t=1}^{j}i_t+\prod_{t=j+1}^{r}i_t
\geq
\prod_{t=1}^{j}i_{\sigma(t)}
+\prod_{t=j+1}^{r}i_{\sigma(t)}.
\]
\end{itemize}
\end{lemma}

\begin{proof}
(i) Let
\[
A=\prod_{t=1}^{j}i_t,
\qquad
B=\prod_{t=j+2}^{r}i_t.
\]
Then
\[
\begin{aligned}
\left(\prod_{t=1}^{j+1}i_t+
\prod_{t=j+2}^{r}i_t\right)
-\left(\prod_{t=1}^{j}i_t+
\prod_{t=j+1}^{r}i_t\right)
&\qquad=(Ai_{j+1}+B)-(A+Bi_{j+1})\\
&\qquad=(A-B)(i_{j+1}-1).
\end{aligned}
\]
Since $j\geq r-j$, we have $j>r-j-1$. Moreover, every
factor of $A$ is at least as large as every factor of $B$.
As all factors are at least $1$, it follows that $A\geq B$.
Hence the difference is nonnegative.

If $i_{j+1}\geq2$, then $i_t\geq2$ for every
$1\leq t\leq j$. Since $A$ has strictly more factors than
$B$, and every factor of $A$ is at least as large as every
factor of $B$, we obtain $A>B$. Thus the inequality is
strict.

(ii) Let
\[
S=\{1,\ldots,j\},\qquad T=\{j+1,\ldots,r\},
\]
and
\[
U=\{\sigma(1),\ldots,\sigma(j)\},\qquad
V=\{\sigma(j+1),\ldots,\sigma(r)\}.
\]
If $U=S$ or $U=T$, then the two sides of the desired
inequality are equal.

Otherwise, define
\[
X_1=S\cap U,  X_2=S\cap V,
X_3=T\cap V, \text{ and } X_4=T\cap U.
\]
%We allow these sets to be empty, with the convention that an empty product is equal to $1$. 
Let
\[
A_\ell=\prod_{s\in X_\ell}i_s,
\qquad \ell\in\{1,2,3,4\}.
\]
Then
\[
\begin{aligned}
\prod_{t=1}^{j}i_t+\prod_{t=j+1}^{r}i_t
&=A_1A_2+A_3A_4,\\
\prod_{t=1}^{j}i_{\sigma(t)}
+\prod_{t=j+1}^{r}i_{\sigma(t)}
&=A_1A_4+A_3A_2.
\end{aligned}
\]
Consequently,
\[
\begin{aligned}
\prod_{t=1}^{j}i_t+\prod_{t=j+1}^{r}i_t
-\prod_{t=1}^{j}i_{\sigma(t)}
-\prod_{t=j+1}^{r}i_{\sigma(t)}
&=A_1(A_2-A_4)+A_3(A_4-A_2)\\
&=(A_1-A_3)(A_2-A_4).
\end{aligned}
\]

Now, since $|S|=|U|=j$ and $|T|=|V|=r-j$, we have
\[
|X_2|=|X_4|
\quad\text{and}\quad
|X_1|-|X_3|=2j-r\geq0.
\]
This is because $|X_1|+|X_2|=j=|X_1|+|X_3|.$
Furthermore, every index in $X_1$ is smaller than every
index in $X_3$, and every index in $X_2$ is smaller than
every index in $X_4$. Since
$i_1\geq\cdots\geq i_r\geq1$, it follows that
\[
A_1\geq A_3
\qquad\text{and}\qquad
A_2\geq A_4.
\]
Therefore,
\[
(A_1-A_3)(A_2-A_4)\geq0,
\]
which establishes the desired inequality.
\end{proof}

Next, we show that, in order to maximize the number of subtrees, vertices of larger degree should be incident with branches containing larger numbers of subtrees that cover the root. Furthermore, transferring branches from one vertex to another so as to increase the degree of an already higher-degree vertex further increases the total number of subtrees.

%Next we record a transformation that will be used to compare the
%distribution of branches between two vertices.

Let $T_1,\ldots,T_r$ be trees rooted at $x_1,\ldots,x_r$, respectively,
and let $u$ and $v$ be vertices of a tree $H$. We denote by
$H(u,T_1,\ldots,T_j,v,T_{j+1},\ldots,T_r)$ the tree obtained by merging the roots of  $T_1,\ldots,T_j$ with $u$ and the roots of $T_{j+1},\ldots,T_r$ with $v$.

\begin{lemma}
\label{Lem:GenTrans}
Let
$$
T=H(u,T_1,\ldots,T_j,v,T_{j+1},\ldots,T_r),
$$
where $j\geq r-j$. Suppose that
$$
N(H,u,\overline v)\geq N(H,\overline u,v).
$$
Then there is a permutation $\sigma$ of $\{1,\ldots,r\}$ such that
\begin{align*}
&N\big(
H(u,T_{\sigma(1)},\ldots,T_{\sigma(j+1)},
v,T_{\sigma(j+2)},\ldots,T_{\sigma(r)})
\big)\\
&\hspace{4cm}\geq N\bigl(
H(u,T_{\sigma(1)},\ldots,T_{\sigma(j)},
v,T_{\sigma(j+1)},\ldots,T_{\sigma(r)})
\bigr)\geq N(T).
\end{align*}
\end{lemma}

\begin{proof}
For each rooted tree $T_t$, let
$$
i_t=N(T_t,x_t)+1.
$$
Thus $i_t\geq2$. Partition the subtrees of $T$ according to whether
they contain $u$ and $v$. The contribution of subtrees whose
intersection with $H$ contains both $u$ and $v$, neither $u$ nor $v$,
or lies entirely inside one of the rooted trees is invariant under
permuting the $T_t$s. Let $\sigma$ be a permutation of $\{1,\dots,r\}$ such that 
$$
N(T_{\sigma(1)},x_{\sigma(1)})\geq \dots \geq N(T_{\sigma(r)},x_{\sigma(r)})\quad \text{and thus} \quad i_{\sigma(1)}\geq \dots \geq i_{\sigma(r)}.
$$
Then, using Lemma \ref{Lem:Seq} (ii), we have
\begin{align*}
&N(H(u,T_{\sigma(1)},\ldots,T_{\sigma(j)},v,T_{\sigma(j+1)},\dots,T_{\sigma(r)}) - N(H(u,T_1,\ldots,T_j,v,T_{j+1},\dots,T_{r})\\
&=N(H,u,\overline v)\prod_{t=1}^{j}i_{\sigma(t)}
+
N(H,\overline u,v)\prod_{t=j+1}^{r}i_{\sigma(t)} -N(H,u,\overline v)\prod_{t=1}^{j}i_t
- N(H,\overline u,v)\prod_{t=j+1}^{r}i_t\\
&=\big(N(H,u,\overline v)-N(H,\overline u,v)\big)\left(\prod_{t=1}^{j}i_{\sigma(t)}- \prod_{t=1}^{j}i_{t}\right)\\
&\hspace{3cm}+N(H,\overline u,v)\left( \prod_{t=1}^{j}i_{\sigma(t)}
+\prod_{t=j+1}^{r}i_{\sigma(t)}-\prod_{t=1}^{j}i_{t}
-\prod_{t=j+1}^{r}i_{t}\right) \geq 0.\end{align*}

Using Lemma \ref{Lem:Seq} (i) and the fact that $i_t\geq 2$ for all $t$, we have
\begin{align*}
&N(H(u,T_{\sigma(1)},\ldots,T_{\sigma(j+1)},v,T_{\sigma(j+2)},\dots,T_{\sigma(r)}) - N(H(u,T_{\sigma(1)},\ldots,T_{\sigma(j)},v,T_{\sigma(j+1)},\dots,T_{\sigma(r)})\\
&=\big(N(H,u,\overline v)-N(H,\overline u,v)\big)\left(\prod_{t=1}^{j+1}i_{\sigma(t)}- \prod_{t=1}^{j}i_{\sigma(t)}\right)\\
&\hspace{3cm}+N(H,\overline u,v)\left( \prod_{t=1}^{j+1}i_{\sigma(t)}
+\prod_{t=j+2}^{r}i_{\sigma(t)}-\prod_{t=1}^{j}i_{\sigma(t)}
-\prod_{t=j+1}^{r}i_{\sigma(t)}\right) > 0.\end{align*}

\end{proof}

%\subsection{Number of branching vertices in the extremal trees}

\begin{lemma}
\label{Lem:BrNumb}
If
$
T\in\mathcal T^{\geq s}(\ell_1,\ldots,\ell_m)
$
has the maximum number of subtrees, then $T$ has exactly $s$ branching vertices.
\end{lemma}

\begin{proof}
Let $b$ be the number of branching vertices in $T$.
By definition, $b\geq s$. Suppose that $b>s$. Then $b\geq 2$. Choose two vertices $u$ and $v$ ends of a segment in $T$. Apply Lemma~\ref{Lem:Switch} by moving
all branches incident with $v$, except the branch containing the chosen
segment, from $v$ to $u$. The lengths of all segments are preserved:
the moved branches retain their lengths, and the $u$--$v$ segment still
has the same length, with $v$ becoming a leaf. Thus the resulting tree
$T'$ belongs to $\mathcal T^{\geq s}(\ell_1,\ldots,\ell_m)$, while the
number of branching vertices decreases by one.

Since both $u$ and $v$ are branching vertices, Lemma~\ref{Lem:Switch}
gives
$$
N(T')>N(T).
$$
This contradicts the maximality of $T$. Hence $b=s$.
\end{proof}

We next discuss the degree distribution. The next lemma follows immediately by iteration of Lemma \ref{Lem:GenTrans}. We skip the proof.% that will be needed for the case $s=2$.

\begin{lemma}
\label{Lem:DegBr}
Let
$$
T\in\mathcal T^{\geq s}(\ell_1,\ldots,\ell_m)
$$
has the maximum number of subtrees. Then all but at most
one of its branching vertices have degree $3$. Moreover, if $u$ and
$v$ are branching vertices with $\deg(u)<\deg(v)$, then every pendant
segment at $v$ can be chosen to be at least as long as every pendant
segment at $u$.
\end{lemma}

\section{Trees with at least two branching vertices}
\label{Sec:2b}
In this section we characterize the elements of $\mathcal T^{\geq2}
(\ell_1,\ldots,\ell_m)$ with the largest number of subtrees. 
By Lemmas \ref{Lem:BrNumb} and \ref{Lem:DegBr}, we can restrict to elements with exactly $2$ branching vertices say $u$ and $v$, where $\deg(u)=3$, and any pendant segment attached at $u$ is not longer than any pendant segment at $v$. For the rest of this section the tree $T$ is assumed to have this property.

\subsection{Exact formula for $N(T)$}

There is precisely one segment whose two end-vertices are the branching
vertices $u$ and $v$. We call it the \emph{branching segment} and denote
its length by $c$. All other segments are pendant segments. Let their
lengths be $a_1,\ldots,a_{m-1}$.

Suppose the pendant segments incident with $u$ have lengths
$a_1,\ldots,a_r$ and those incident with $v$ have lengths
$a_{r+1},\ldots,a_{m-1}$. Define
$$
P_u=\prod_{i=1}^{r}(a_i+1),
\qquad
P_v=\prod_{i=r+1}^{m-1}(a_i+1).
$$
Since both branching vertices have degree at least $3$, both groups
contain at least two pendant segments. The total number of subtrees is
\begin{align}
N(T)
&=
P_uP_v+c(P_u+P_v)
+\sum_{i=1}^{m-1}\frac{a_i(a_i+1)}{2}
+\frac{c(c-1)}{2}\nonumber\\
\label{Eq:Fors2}
&=
P_uP_v+c(P_u+P_v)
+\sum_{i=1}^{m}\frac{a_i(a_i+1)}{2}
-c.
\end{align}

This is because every subtree belongs to one of four classes.

\medskip
\noindent
\textbf{Class 1: subtrees containing both $u$ and $v$.}
Such a subtree must contain the whole branching segment. On a pendant
segment of length $a_i$, there are $a_i+1$ choices for the initial
portion beginning at its branching vertex. Hence there are
$$
P_uP_v
$$
such subtrees.

\medskip
\noindent
\textbf{Class 2: subtrees containing exactly one of $u$ and $v$.}
If a subtree contains $u$ but not $v$, it may extend $0,1,\ldots,c-1$
edges along the branching segment, giving $c$ choices. The pendant
segments at $u$ may then be chosen independently, giving $cP_u$
subtrees. Similarly, there are $cP_v$ subtrees containing $v$ but not
$u$.

\medskip
\noindent
\textbf{Class 3: subtrees contained strictly inside a pendant segment.}
A path of length $a_i$ contains
$$
\frac{a_i(a_i+1)}{2}
$$
nonempty subpaths. Hence this class contributes
$$
\sum_{i=1}^{m-1}\frac{a_i(a_i+1)}{2}.
$$

\medskip
\noindent
\textbf{Class 4: subtrees contained strictly inside the branching
segment.}
After deleting $u$ and $v$, the branching segment leaves a path on
$c-1$ vertices. Its number of nonempty subpaths is
$$
\frac{c(c-1)}{2}.
$$

Adding the four classes gives the displayed formula.

\subsection{An optimization lemma}

We now determine which segment must be the branching segment.

\begin{lemma}
\label{Lem:BrSeg}
Let
$$
\ell_1\geq\ell_2\geq\cdots\geq\ell_m\geq1,
\qquad m\geq5.
$$
Among all trees with exactly two branching vertices and segment sequence
$(\ell_1,\ldots,\ell_m)$, the length of the branching segment in a tree maximizing the total number of subtrees
must be $\ell_m$.
\end{lemma}

\begin{proof}
Let $T$ maximize $N(T)$ among trees with exactly two branching vertices and segment sequence $(\ell_1,\ldots,\ell_m)$.
By Lemma~\ref{Lem:DegBr}, we may label the branching vertices $u$ and
$v$ so that $u$ has degree $3$ and every pendant segment at $u$ is not
longer than any pendant segment at $v$. Let the branching segment
have length $c$.

From \eqref{Eq:Fors2},
$$
N(T)=F(c)+C(c),
$$
where
$$
F(c)=P_uP_v+c(P_u+P_v)
$$
and
$$
C(c)=
\sum_{i=1}^{m}\frac{\ell_i(\ell_i+1)}{2}-c.
$$

Suppose that a pendant segment of length $a_i<c$ is attached at $u$.
Swap this pendant segment with the branching segment, to get the tree $T'$. The segment
sequence is unchanged, and the new value of $c$ is $a_i$. Put
$$
q=\frac{P_u}{a_i+1}.
$$
Since $u$ has degree $3$, it has another pendant segment, and hence
$q\geq2$. The new product at $u$ is
$$
P_u'=q(c+1),
$$
while $P_v$ is unchanged. Therefore
$$
\begin{aligned}
F(a_i)-F(c)
={}&P_uP_v\left(\frac{c+1}{a_i+1}-1\right)
+P_u\left(a_i\frac{c+1}{a_i+1}-c\right)
+P_v(a_i-c)\\
={}&(c-a_i)
\left(
\frac{P_uP_v-P_u}{a_i+1}-P_v
\right)\\
={}&(c-a_i)\bigl((q-1)P_v-q\bigr).
\end{aligned}
$$
Since $q\geq2$ and $P_v\geq4$, we have
$$
(q-1)P_v-q\geq P_v-2>0.
$$
Thus
$$
F(a_i)>F(c).
$$
Moreover,
$$
C(a_i)-C(c)=c-a_i>0.
$$
Consequently $N(T')>N(T)$, a contradiction.

Hence every pendant segment at $u$ has length at least $c$. Since
$u$ has two pendant segments, the branching segment is not longer than
the two shortest pendant segments. It follows that $c=\ell_m$.
\end{proof}

%Stop
\subsection{Main theorem}

We are now ready to state the main result.

\begin{theorem}
\label{Th:Main2}
Let
$$
\ell_1\geq\ell_2\geq\cdots\geq\ell_m\geq1,
\qquad m\geq5.
$$
Among all trees in
$$
\mathcal T^{\geq2}(\ell_1,\ldots,\ell_m),
$$
the maximum number of subtrees is attained by the tree
$B(\ell_1,\ldots,\ell_m)$ constructed as follows:
\begin{enumerate}[label=(\roman*)]
\item take two branching vertices $u$ and $v$;
\item join $u$ and $v$ by a segment of length $\ell_m$;
\item attach to $v$ pendant segments of lengths
$\ell_1,\ldots,\ell_{m-3}$;
\item attach to $u$ pendant segments of lengths
$\ell_{m-2}$ and $\ell_{m-1}$, so that $\deg(v)=m-2$ and $\deg(u)=3$.
\end{enumerate}

The maximum total number of subtrees is
$$
N_{\max}
=
\prod_{i=1}^{m-1}(\ell_i+1)+\ell_m\left(\prod_{i=1}^{m-3}(\ell_i+1)+(\ell_{m-2}+1)(\ell_{m-1}+1)\right)
+\sum_{i=1}^{m}\frac{\ell_i(\ell_i+1)}{2}-\ell_m.
$$
\end{theorem}

\begin{proof}
Let $T$ be an extremal tree in
$\mathcal T^{\geq2}(\ell_1,\ldots,\ell_m)$. By
Lemma~\ref{Lem:BrNumb}, $T$ has exactly two branching vertices.
By Lemma~\ref{Lem:BrSeg}, its branching segment has length $\ell_m$.
By Lemma~\ref{Lem:DegBr}, one branching vertex has degree $3$ and the
pendant segments at the other branching vertex are no shorter than
those at the degree-$3$ vertex. Hence the two pendant segments at the
degree-$3$ vertex have lengths $\ell_{m-2}$ and $\ell_{m-1}$, while the
remaining $m-3$ segments have lengths
$\ell_1,\ldots,\ell_{m-3}$.

Applying \eqref{Eq:Fors2} to this structure gives the expression of $N_{max}$.
\end{proof}

\section{Trees with at least three branching vertices}
\label{sec:three_branching}

In this section, we consider the subfamily
$\mathcal T^{\geq3}(\ell_1,\ldots,\ell_m)$ of trees having prescribed
segment sequence
$$
\ell_1\geq \ell_2\geq\cdots\geq \ell_m\geq1,
\qquad m\geq7,
$$
and at least three branching vertices.

As established by Lemma~\ref{Lem:BrNumb}, the tree in $\mathcal T^{\geq3}(\ell_1,\ldots,\ell_m)$ with the largest number of subtrees has exactly three
branching vertices. 

Since there are exactly three branching vertices, their minimal
connecting subtree is a path. 

Let the branching vertices be $u_1,u_2$ and $u_3$, and the two segments joining consecutive branching vertices have
lengths $c_1$ and $c_2$, respectively. The remaining $m-2$ segments
are pendant segments attached to $u_1,u_2$ or $u_3$. 

By Lemma~\ref{Lem:DegBr}, at least two of the branching vertices have degree $3$. By reversing the labelling if needed, we can assume that $\deg(u_1)=3$. We will see later on that either $u_2$ or $u_3$ may be the unique branching vertex having degree greater than $3$, depending on the provided segment sequence.

We write 
$$
T=T(a_1,a_2;c_1;a_{3},\dots,a_{r_1+2};c_2;a_{r_1+3},\dots,a_{r_1+r_2+2}),
$$
where $a_1,a_2$ are the lengths of the pendant segments at $u_1$, $a_{3},\dots,a_{r_1+2}$ the lengths of those at $u_2$ and $a_{r_1+3},\dots,a_{r_1+r_2+2}$ the lengths of those at $u_3$. The length of the segment from $u_1$ to $u_2$ is $c_1$, and the length of the segment joining $u_2$ to $u_3$ is $c_2$.

We are now going to prove that $c_1\leq c_2$ and they are the smallest entries in the segment sequence. We start with a technical lemma.
\begin{lemma}
\label{Lem:ShortBr}
Let $F=H(v,L_1,L_2)$ be a graph obtained by merging one end point of each segments $L_1$ and $L_2$ to a vertex $v$ of a connected graph $H$ with at least $2$ vertices. For $i\in\{1,2\}$, let $v_i$ be the leaf of $F$ at the end of $L_i$, and $\ell_i$ the length of $L_i$. If $\ell_1\leq \ell_2$, then $N(F,v_1)\geq N(F,v_2)$ with equality if and only if $\ell_1=\ell_2$. 
\end{lemma}
\begin{proof}
The subtrees containing $v_1$ either lie entirely in $L_1$, or
contain $v$ and an arbitrary initial portion of $L_2$. Hence
$$
N(F,v_1)=\ell_1+N(H,v)(\ell_2+1).
$$
Similarly,
$$
N(F,v_2)=\ell_2+N(H,v)(\ell_1+1).
$$
Therefore
$$
N(F,v_1)-N(F,v_2)
=(N(H,v)-1)(\ell_2-\ell_1).
$$
With $|V(H)|\geq 2$, we have $N(H,v)\geq 2$ and thus $N(F,v_1)-N(F,v_2)>0$ if $\ell_1<\ell_2$, $N(F,v_1)-N(F,v_2)=0$ if $\ell_1=\ell_2$.
\end{proof}
The following lemma is an immediate consequence of Lemma \ref{Lem:ShortBr}. It means that attaching a new branch at the leaf end of a shorter segment makes the number of subtrees larger than attaching it at the leaf end of the longer segment, provided that the two segments share a common end.
\begin{lemma}
\label{Lem:ChooseSeg}
Let $F=H(v,L_1,L_2), v_1,v_2, \ell_1$ and $\ell_2$ be as in Lemma \ref{Lem:ShortBr}. Let $T_i$ be obtained by merging a vertex $u$ of a connected graph $K$ with more than one vertex to $v_i$ of $F$. Then, if $\ell_1<\ell_2$, we have 
$$
N(T_1)>N(T_2).
$$ 
\end{lemma}
\begin{proof}
$$
\begin{aligned}
N(T_1)&=N(F)+N(K) +(N(F,v_1)-1)(N(K,u)-1),\\
N(T_2)&=N(F)+N(K) +(N(F,v_2)-1)(N(K,u)-1)
\end{aligned}$$
and 
$$
\begin{aligned}
N(T_1)-N(T_2)=(N(F,v_1)-N(F,v_2))(N(K,u)-1)>0.
\end{aligned}$$
Since $\ell_1<\ell_2$, by Lemma \ref{Lem:ShortBr}, we have $N(F,v_1)>N(F,v_2)$.
\end{proof}
We now start to use the lemmas to get some information about the structure of the extremal graphs.
\begin{lemma}
\label{Lem:Last}
If
$$
T=T(a_1,a_{2};c_1;a_{3},\dots,a_{r_1+2};c_2;a_{r_1+3},\dots,a_{r_1+r_2+2 }),
$$
has the maximum number of subtrees, then 
after reversing the labelling if necessary, we have
$$
c_1\leq c_2 \leq \min\{a_1,a_2\}\leq \max\{a_1,a_2\}\leq \min\{a_3,\dots,a_{r_1+r_2+2}\}.
$$
\end{lemma}
\begin{proof}
Recall that $u_1$ has degree $3$, with pendant segments of lengths
$a_1,a_2$, while $u_2$ and $u_3$ are joined by the segment of length
$c_2$, and $u_1$ and $u_2$ are joined by the segment of length $c_1$.

By Lemma~\ref{Lem:GenTrans}, we can reorder branches between any two
branching vertices so that all the ones with the largest number of subtrees
containing the root go to the side with the largest-degree branching
vertex. Hence, by reversing the labelling if needed, we have
\begin{equation}
\label{Eq:Leq}
\max\{a_1,a_2\}
\leq
\min\{a_3,\ldots,a_{r_1+r_2+2}\}.
\end{equation}
By Lemma \ref{Lem:ChooseSeg}, we must have $c_1\leq \min\{a_1,a_2\}$, otherwise we could move $u_2$ to a leaf at an end of a shorter segment and increase the number of subtrees. By similar reason, we also have 
$$
c_2\leq \min\{a_3,\dots,a_{r_1+r_2+2}\}.
$$

It is only left to show that $c_2\leq \min\{a_1,a_2\}.$ Suppose that $c_2>a_2$. Let $T'$ be the tree obtained from $T$ by swapping the pendant path of length $a_2$ at $u_1$ with the braching segment of length $c_2$ that joins $u_2$ to $u_3$.
The segment
sequence is unchanged.

Let
$$
A=(a_1+1)(a_2+1),\qquad
B=\prod_{i=3}^{r_1+2}(a_i+1),\qquad
C=\prod_{i=r_1+3}^{r_1+r_2+2}(a_i+1).
$$
For $T$, the subtrees containing branching vertices can be counted
according to which of $u_1,u_2,u_3$ they contain. Hence, apart from
subtrees lying entirely inside a segment, their number is
\begin{equation}
\label{Eq:ForT}
ABC+c_2AB+c_1BC+c_1A+c_1c_2B+c_2C.
\end{equation}
The remaining subtrees depend only on the multiset of segment lengths.
Since $T$ and $T'$ have the same segment sequence, these contributions
are equal.

In $T'$, the factor corresponding to the two pendant segments at
$u_1$ becomes
$$
A'=(a_1+1)(c_2+1),
$$
and the segment joining $u_2$ and $u_3$ has length $a_2$. Consequently,
the difference between the numbers of subtrees containing at least one
branching vertex is
$$
\begin{aligned}
N(T')-N(T)
&=A'BC+a_2A'B+c_1BC+c_1A'+c_1a_2B+a_2C\\
&-\bigl(ABC+c_2AB+c_1BC+c_1A+c_1c_2B+c_2C\bigr)\\
&=(c_2-a_2)
\Big(
B C(a_1+1)-B(a_1+1)+c_1(a_1+1)-c_1B-C
\Big)\\
&=(c_2-a_2)
\Big(
B\big((a_1+1)(C-1)-c_1\big)-C+c_1(a_1+1)
\Big).
\end{aligned}$$
Since $u_2$ and $u_3$ are branching vertices, we have $B\geq2$ and
$C\geq4$. Also $a_1\geq1$ and $c_1\geq1$. Therefore
$$
\begin{aligned}
B\big((a_1+1)(C-1)-c_1\big)-C+c_1(a_1+1)
&\geq 2\big(2(C-1)-c_1\big)-C+2c_1\\
&=4(C-1)-C=3C-4>0.
\end{aligned}$$
It follows that
$$
N(T')>N(T),
$$
contradicting the maximality of $T$. Hence
$$
c_2\leq a_2.
$$
By interchanging $a_1$ and $a_2$ if necessary, we obtain
$$
c_2\leq\min\{a_1,a_2\}.
$$

Combining the inequalities already established gives
$$
\max\{c_1, c_2\}
\leq \min\{a_1,a_2\}
\leq \max\{a_1,a_2\}
\leq
\min\{a_3,\ldots,a_{r_1+r_2+2}\}.
$$
It is now left to show that $c_2\leq c_1$. Suppose that $c_2>c_1$. Let $T'$ be obtained from $T$ by swapping the two branching segments. Then, using \eqref{Eq:ForT}, we have
$$
\begin{aligned}
N(T')-N(T)
&= c_1AB+c_2BC+c_2A+c_1C- (
c_2AB+c_1BC+c_1A+c_2C)\\
& = (c_2-c_1)\big(-AB+BC+A-C\big)
= (c_2-c_1)\big(C-A)(B-1)>0
\end{aligned}$$
if $C\neq A$, and contradicts the maximality of $T$. Note that from $\max\{a_1,a_2\}
\leq
\min\{a_3,\ldots,a_{r_1+r_2+2}\}$, we have $C\geq A$. Given \eqref{Eq:Leq}, $C=A$ implies that the tree induced by the pendant segments at $u_3$ is isomorphic to the tree induced by those at $u_1$, so we can just swap the name $u_1$ and $u_3$ as well as $c_1$ and $c_2$ without affecting any of the inequalities already proven, and get $c_2\leq c_1$.  
\end{proof}

We are now ready for the main theorem.

\begin{theorem}
\label{Th:MainBr3}
Let $(\ell_1,\dots,\ell_m)$ be a segment sequence, where $m\geq 7$. If 
$$
(\ell_{m-2}+1)(\ell_{m-3}+1)+\ell_{m-1}> \ell_{m-5}+1,
$$
then 
$$
T(\ell_{m-3},\ell_{m-2};\ell_{m-1};\ell_{1},\dots,\ell_{m-6};\ell_{m};\ell_{m-4},\ell_{m-5})
$$
has the largest number of subtrees among all elements of $\mathcal T^{\geq3}((\ell_1,\dots,\ell_m))$.

If $$
(\ell_{m-2}+1)(\ell_{m-3}+1)+\ell_{m-1}< \ell_{m-5}+1,
$$
then
$$
T(\ell_{m-3},\ell_{m-2};\ell_{m-1};\ell_{m-4};\ell_{m};\ell_{1},\dots,\ell_{m-5}).
$$
has the largest number of subtrees among all elements of $\mathcal T^{\geq3}((\ell_1,\dots,\ell_m))$.

If  $$
(\ell_{m-2}+1)(\ell_{m-3}+1)+\ell_{m-1}= \ell_{m-5}+1,
$$
then the above two trees attain the maximum number of subtrees.
\end{theorem}

\begin{proof}
Let $(\ell_1,\dots,\ell_m)$ be a segment sequence, with $m\geq 7$. 

Let $T\in \mathcal T^{\geq3}(\ell_1,\dots,\ell_m)$ has the maximum number of subtrees.

By Lemma \ref{Lem:Last}, $T$ is of the form 
$$
T=T(a_1,a_{2};c_1;a_{3},\dots,a_{r_1+2};c_2;a_{r_1+3},\dots,a_{r_1+r_2+2}),
$$ with
$$
c_2\leq c_1 \leq \min\{a_1,a_2\}\leq \max\{a_1,a_2\}\leq \min\{a_3,\dots,a_{r_1+r_2+2}\}.
$$
This already means that 
$$
T=T(\ell_{m-3},\ell_{m-2};\ell_{m-1};a_{3},\dots,a_{r_1+2};\ell_{m};a_{r_1+3},\dots,a_{r_1+r_2+2}),
$$

Suppose that the condition 
\begin{equation}
\label{Eq:Cond}
(\ell_{m-2}+1)(\ell_{m-3}+1)+\ell_{m-1}> \ell_{m-5}+1
\end{equation}
holds. 

If $m=7$ all branching vertices have degree $3$. Condition \eqref{Eq:Cond} means that the branch of $u_2$ containing $u_1$ contains more subtrees containing $u_2$ than any possible branch of $u_3$ with length different than $\ell_1=\ell_{m-6}$. So, by Lemma \ref{Lem:GenTrans}, $u_2$ must have a longest segment. Thus $T=T(\ell_{m-3},\ell_{m-2};\ell_{m-1};\ell_{m-6};\ell_{m};\ell_{m-4},\ell_{m-5})$ as desired. 

For $m>7$, one branching vertex must have degree greater than $3$.

We show that $\deg(u_3)=3$. Suppose, for contradiction, that $\deg(u_3)\geq 4$, that is $r_2\geq 3$. Then, we must have $\deg(u_2)=3$ and $r_1=1$. Then 
$$
T=T(\ell_{m-3},\ell_{m-2};\ell_{m-1};a_{3};\ell_{m};a_{4},\dots,a_{m-2}).
$$
Since, $\deg(u_2)<\deg(u_3)$, by Lemma \ref{Lem:GenTrans}, we must have
$$
a_3\leq \min\{a_4,\dots,a_{m-2}\}.
$$
So
$$
T=T(\ell_{m-3},\ell_{m-2};\ell_{m-1};\ell_{m-4};\ell_{m};\ell_{m-5},\dots,\ell_{1}).
$$

 Let

$$
A=\prod_{i=m-3}^{m-2}(\ell_i+1),\qquad
B=\ell_{m-4}+1,\qquad
C=\prod_{i=1}^{m-6}(\ell_i+1).
$$
Then the number of subtrees in $T$ that do not lie entirely inside one segment is 

\begin{align}
N^*(T)\nonumber
&=ABC(\ell_{m-5}+1)+\ell_mAB+\ell_{m-1}BC(\ell_{m-5}+1)\nonumber\\
&\hspace{4cm}+\ell_{m-1}A+\ell_m\ell_{m-1}B+\ell_mC(\ell_{m-5}+1)\nonumber\\
\label{Eq:temp1}
&=(A+\ell_{m-1})B(C(\ell_{m-5}+1)+\ell_m)
+\ell_{m-1}A+\ell_mC(\ell_{m-5}+1).
\end{align}

Let $T'$ be the tree obtained by swapping the pendant segment at $u_2$ with the $m-6$ segments at $u_3$ with lengths $\ell_{1},\dots,\ell_{m-6}$, respectively.

Then the number of subtrees in $T'$ that do not lie entirely inside one segment can be obtained from \eqref{Eq:temp1} by swapping $B$ and $C$: 
$$
\begin{aligned}
N^*(T')
&=(A+\ell_{m-1})C(B(\ell_{m-5}+1)+\ell_m)
+\ell_{m-1}A+\ell_mB(\ell_{m-5}+1).
\end{aligned}$$
and 

\begin{align}
N(T')-N(T)
&=(A+\ell_{m-1})\ell_m(C-B)
+\ell_m(B-C)(\ell_{m-5}+1)\nonumber\\
\label{Eq:Diff}
&=(C-B)(A+\ell_{m-1}-(\ell_{m-5}+1))>0
\end{align}
Since $C>B$ and by condition \eqref{Eq:Cond} $A+\ell_{m-1}-(\ell_{m-5}+1)>0$. But $N(T')-N(T)>0$ contradicts the maximality of $T$. Hence, $u_3$ cannot have degree greater than $3$ for this case. It has to be $u_2$. And by Lemma \ref{Lem:GenTrans}, $u_2$ must have a longest segments. So, we finally have the desired structure. 

Suppose that 
$$
(\ell_{m-2}+1)(\ell_{m-3}+1)+\ell_{m-1}< \ell_{m-5}+1
$$
Since $u_3$ must have at least two pendant segments, it must have one with length greater or equal to $\ell_{m-5}$. By Lemma \ref{Lem:GenTrans}, all pendant segments of $u_3$ must have lengths greater than or equal to that of any pendant segment at $u_2$, and thus $u_3$ has the largest degree among $u_2$ $u_3$. Hence
$$
T=T(\ell_{m-3},\ell_{m-2};\ell_{m-1};\ell_{m-4};\ell_{m};\ell_{1},\dots,\ell_{m-5}).
$$
If
\begin{equation}
\label{Eq:Fin}%Stop
(\ell_{m-2}+1)(\ell_{m-3}+1)+\ell_{m-1}= \ell_{m-5}+1,
\end{equation}
$$
T(\ell_{m-3},\ell_{m-2};\ell_{m-1};\ell_{m-4};\ell_{m};\ell_{1},\dots,\ell_{m-5}).
$$
and 
$$
T(\ell_{m-3},\ell_{m-2};\ell_{m-1};\ell_{1},\dots,\ell_{m-6};\ell_{m};\ell_{m-4},\ell_{m-5})
$$
are the only treess of the type
$$T(\ell_{m-3},\ell_{m-2};\ell_{m-1};a_{3},\dots,a_{r_1+2};\ell_{m};a_{r_1+3},\dots,a_{r_1+r_2+2}),$$
that satisfy Lemma \ref{Lem:GenTrans}. So, they are the only candidates for maximum number of subtrees. Given the expression of the difference in \eqref{Eq:Diff}, \eqref{Eq:Fin} implies that they have the same number of subtrees, thus they are both maximal trees.

\end{proof}

%
% ============================================================
\bibliographystyle{plain}

\end{document}